\documentclass[11pt,a4paper]{article}
\usepackage[margin=27mm,top=26mm,bottom=28mm,headheight=14pt]{geometry}
\usepackage[T1]{fontenc}
\usepackage{amsmath,amssymb,amsthm}
\usepackage{stix}
\usepackage{graphicx}
\usepackage{microtype}
\usepackage[section]{placeins}
\usepackage[numbers,sort&compress]{natbib}
\usepackage{xcolor}
\definecolor{ink}{HTML}{174965}
\usepackage[colorlinks=true,linkcolor=ink,citecolor=ink,urlcolor=ink]{hyperref}
\hypersetup{pdftitle={On the Expected Number of Real Zeros of Random Modular Forms},pdfauthor={Recep \"Ozkan}}
\newtheorem{theorem}{Theorem}[section]
\newtheorem{proposition}[theorem]{Proposition}
\newtheorem{lemma}[theorem]{Lemma}
\newtheorem{corollary}[theorem]{Corollary}
\theoremstyle{definition}
\newtheorem{definition}[theorem]{Definition}

\renewcommand{\Re}{\operatorname{Re}}
\renewcommand{\Im}{\operatorname{Im}}
\newcommand{\HH}{\mathbb{H}}
\newcommand{\ZZ}{\mathbb{Z}}
\newcommand{\CC}{\mathbb{C}}

\title{On the Expected Number of Real Zeros\\[3pt]of Random Modular Forms}
\author{Recep \"Ozkan}
\date{}
\makeatletter
\renewcommand{\maketitle}{%
\begin{center}
{\LARGE\bfseries \@title\par}
\vspace{11pt}
{\large \@author\par}
\vspace{5pt}
{\small Presidency Office, Department of Mathematics, Middle East Technical University (METU)\\
\"Universiteler Mahallesi, 06800 Ankara, T\"urkiye\\[3pt]
Department of Mathematics, Aarhus University, Ny Munkegade 118, 8000 Aarhus C, Denmark\\[4pt]
\href{mailto:rozkan@metu.edu.tr}{rozkan@metu.edu.tr}\quad $\cdot$ \quad
\href{https://orcid.org/0000-0002-6088-3496}{ORCID 0000-0002-6088-3496}\par}
\end{center}}
\makeatother

\begin{document}
\maketitle
\begin{abstract}
We study the expected number of distinct zeros of a random modular form of fixed weight on the real locus of the modular curve for the full modular group, excluding the cusp. We choose independent standard real Gaussian coefficients in a Petersson orthonormal Hecke eigenbasis with real Fourier coefficients. After separating the forced elliptic zeros, we identify the remaining count with the number of real roots of a polynomial whose coefficient covariance is the inverse of a Petersson Gram matrix. We derive an integral formula for the mean and show that finitely many Fourier coefficients suffice to bound it above and below with any prescribed gap. When the space of cusp forms has dimension at least two, the expected counts above height $Y$ on the two vertical geodesics share a leading term of order $e^{-2\pi Y}$. Their $e^{-4\pi Y}$ coefficients sum to zero. We express the leading coefficient through a weighted variance of Hecke eigenvalues and give explicit bounds at finite heights. At weight $36$, we obtain a mean of $1.89426429174$ with a certified absolute error below $10^{-11}$.
\end{abstract}
{\small
\par}

\newcommand{\E}{\mathbb E}
\newcommand{\R}{\mathbb R}
\newcommand{\Nr}{N_{\mathrm{real}}}
\newcommand{\vct}[1]{\mathbf{#1}}
\section{Introduction}
How many zeros of a modular form lie on the real locus of the modular curve? For the full modular group, three geodesics represent this locus away from the cusp. Two ascend to the cusp, and the third joins the elliptic points along the unit circle. Following Ghosh and Sarnak \citep{ref-ghosh}, we call the zeros on these three geodesics \emph{real zeros}.

The classical theorem of Rankin and Swinnerton-Dyer \citep{ref-rankin-eisenstein} shows that every zero of the Eisenstein series $E_k$ has a representative on the circular arc. Ghosh and Sarnak studied the real zeros of individual holomorphic Hecke cusp forms. We ask how many real zeros to expect when we sample from the real subspace of cusp forms with real Fourier coefficients at a fixed weight.

Let $S_k$ be the space of cusp forms of weight $k$ for the full modular group and put $d_k=\dim_{\CC}S_k$. We study the random modular form
\[
 f_k(z)=\sum_{j=1}^{d_k}a_j F_j^k(z)
\]
where the $a_j$ are independent standard real Gaussian variables and $(F_j^k)_{j=1}^{d_k}$ is a Petersson orthonormal basis of $S_k$ with real Fourier coefficients. A typical sample need not be a Hecke eigenform. The choice of inner product matters because it specifies the covariance of the values of $f_k$.

The starting point is the arc-length approach in the author's thesis
\citep[Sec.~3.3]{ozkan2024real}. On each open arc, the Edelman--Kostlan formula \citep{ref-edelman-zeros} expresses the mean as a spherical length divided by $\pi$. For certain weights, every form in $S_k$ vanishes at one or both elliptic endpoints \citep[p.~465]{ref-ghosh}. At each such \emph{forced zero} $z$, the evaluation vector $(F_j^k(z))_{j=1}^{d_k}$ vanishes and cannot be normalized. The three length integrals in the thesis therefore give the mean on the open arcs. For the full count we add each forced endpoint once, even though it belongs to two arcs.

We show that the remaining count is almost surely the number of real roots of a Gaussian polynomial of degree $d_k-1$. This connects the problem with Kac's study of real roots of random polynomials \citep{ref-kac}. Here the coefficients are generally correlated, with covariance matrix given by the inverse Petersson Gram matrix of an explicit basis.

\noindent\textbf{Main results.}
We give two complementary formulas for the expected number of real zeros at fixed weight. Theorem~\ref{finite} expresses the full mean as a single integral determined by this matrix. Theorem~\ref{arcmain} gives the expected count on any subarc directly from Fourier coefficients. It also separates the contribution of each geodesic from the forced zeros at their shared endpoints.

How do the two vertical geodesics compare above height $Y$? For $d_k\ge2$, Theorem~\ref{tails} shows that their expected counts agree to leading order $e^{-2\pi Y}$ and that the terms of order $e^{-4\pi Y}$ cancel in the sum. Proposition~\ref{tailbounds} gives two-sided bounds for each tail at finite heights under an explicit condition.

How accurately can we compute the full mean? Theorem~\ref{bern} bounds the integral when the Gram matrix is known. Proposition~\ref{gram} shows how to approximate this matrix from finite Fourier data. Corollary~\ref{effective} combines the two estimates to enclose the mean within any prescribed tolerance at fixed weight. Section~\ref{example} gives a rigorous enclosure at weight $36$ and checks it against a second formula based on the discriminant.

\noindent\textbf{Related work.} Ghosh and Sarnak \citep{ref-ghosh} proved lower bounds for the number of real zeros of Hecke eigenforms. For the union of the two open vertical arcs, Matom\"aki \citep[Thms.~1.1--1.2]{mato} improved the bound to $\gg_\varepsilon k^{1/4-\varepsilon}$ unconditionally, with separate bounds $\gg k^{1/300}$ on the imaginary axis and $\gg_\varepsilon k^{1/8-\varepsilon}$ on $\Re z=1/2$. For a proportion tending to one of the normalized Hecke eigenforms of weight $k$, the bound on the union improves to $\gg_\varepsilon k^{1/2-\varepsilon}$ \citep[Thm.~1.3]{mato}.

The model of Ghosh and Sarnak \citep[Secs.~1 and~6]{ref-ghosh} predicts $\sqrt{k}\log k/(2\pi)$ real zeros to leading order for a Hecke eigenform. They replace the normalized Fourier coefficients by independent standard Gaussians, setting aside Hecke multiplicativity. Ghosh and Sarnak expect the model to give the correct order of growth. They suggest using numerical experiments to check the predicted leading constants. In our model the independent Gaussians are the $d_k$ coordinates in a Petersson orthonormal basis of $S_k$. Thus each sample satisfies the modular transformation law, and its Fourier coefficients are generally correlated. This distinction matters even for the comparison of the two vertical geodesics in Section~\ref{vertical}.

For random holomorphic sections, Bayraktar \citep{bayraktar} proves equidistribution of zeros for a class of coefficient laws that includes real Gaussians. Bayraktar, Coman and Marinescu \citep{bcm} establish universality of the limiting zero distribution under moment conditions. Dinh, Marinescu and Schmidt \citep{dms} prove equidistribution for random cusp forms associated with torsion-free finite-index subgroups of $\mathrm{SL}_2(\ZZ)$, while Liu and Zielinski \citep{liu} study fluctuations of linear statistics of zeros on punctured Riemann surfaces. Equidistribution on a surface alone does not determine how many zeros lie on its real locus. Ancona \citep{ancona} studies this count for random sections of high powers of a positive line bundle over a real Riemann surface.

Huang, Lester, Wigman and Yesha \citep[Eqs.~(1.1)--(1.2)]{hlwy} study the supremum with coefficients uniform on the unit sphere in $\CC^{d_k}$. In the real Gaussian model studied in the author's thesis \citep[Ch.~3]{ozkan2024real}, normalizing the coefficient vector preserves the zeros and gives a uniform direction on the real unit sphere.

\section{Random modular forms and the real locus}
\subsection{The space and its real structure}
Let $\Gamma=\mathrm{PSL}_2(\ZZ)$ act on $\HH=\{z=x+iy:y>0\}$ by fractional linear transformations. For even $k$, write $M_k$ for the holomorphic functions satisfying
$f(\gamma z)=(cz+d)^k f(z)$ for $\gamma=\left(\begin{smallmatrix}a&b\\c&d\end{smallmatrix}\right)\in\mathrm{SL}_2(\ZZ)$
and holomorphic at infinity. In the coordinate $q=e^{2\pi iz}$ these have expansions $\sum_{m\ge0}c_m q^m$. The cusp forms $S_k$ have $c_0=0$. Throughout, $k\ge12$ is even and $k\ne14$, precisely the range with $d_k>0$.
We use the Petersson inner product
\[
 \langle f,g\rangle=\int_{\Gamma\backslash\HH} f(z)\overline{g(z)}\,y^{k-2}\,dx\,dy .
\]
For $m\ge1$, let $T_m$ denote the $m$th Hecke operator on $S_k$, normalized so that the coefficient of $q$ in $T_m f$ is the coefficient of $q^m$ in $f$. These operators commute and are self-adjoint \citep{ref-apostol-modular,ref-diamond-modular}. Choose a Petersson orthonormal basis $(F_j^k)$ of simultaneous eigenforms and write
\[
 F_j^k(z)=\sum_{m\ge1}c_m^j q^m,\qquad T_m F_j^k=\lambda_j(m)F_j^k,
\]
where $\lambda_j(m)\in\R$ is the corresponding Hecke eigenvalue. Comparing coefficients of $q$ gives $c_m^j=\lambda_j(m)c_1^j$. If $c_1^j$ vanished, all coefficients would vanish. We therefore fix the phase by requiring $c_1^j>0$, so that every $c_m^j$ is real. For the corresponding reality argument with first coefficient one, see \citep{ref-armendariz}.

\begin{definition}
Following \citep[Def.~3.1.1]{ozkan2024real}, a random modular form of weight $k$ is $f_k=\sum_{j=1}^{d_k}a_j F_j^k$ with i.i.d.\ real coefficients. Throughout the results below $a_j\sim\mathcal N(0,1)$.
\end{definition}
Real orthogonal changes of basis preserve this law. Complex phases generally change it because the coefficients are real.

\subsection{Three geodesics}
\begin{figure}[htbp]
\centering
\includegraphics[width=.55\linewidth]{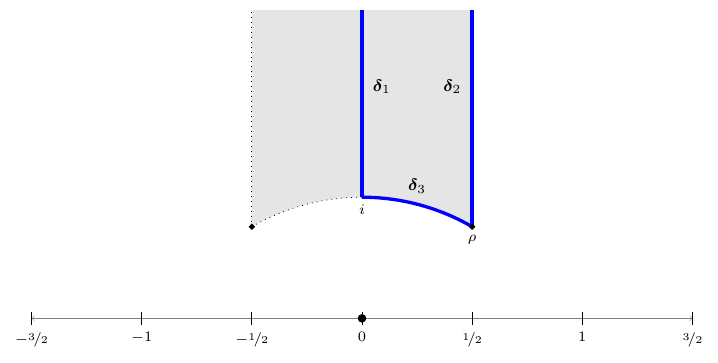}
\caption{The real locus in the standard fundamental domain (schematic, not to scale). The circular arc $\delta_3$ joins the vertical geodesics $\delta_1$ and $\delta_2$ at the elliptic points $i$ and $\rho$, respectively.}
\label{fig:real-locus}
\end{figure}

Put $\rho=e^{\pi i/3}$. In the closed standard region $|\Re z|\le1/2$, $|z|\ge1$, take
\[
 \delta_1=\{it:t\ge1\},\quad
 \delta_2=\{1/2+it:t\ge\sqrt3/2\},\quad
 \delta_3=\{e^{i\theta}:\pi/3\le\theta\le\pi/2\}.
\]
Figure~\ref{fig:real-locus} shows the three geodesics and their elliptic endpoints. Following the notation of Ghosh and Sarnak \citep{ref-ghosh}, write $\delta^*=\bigcup_{\nu=1}^3\delta_\nu$ and $\delta_\nu^\circ$ for the arcs with their finite endpoints removed. The quantity $\Nr(f_k)$ counts the distinct points of $\delta^*$ where $f_k$ vanishes. The cusp is excluded. The shared endpoints $i,\rho$ each represent a single point.

For any $F\in S_k$ with real Fourier coefficients,
$F(-\bar z)=\overline{F(z)}$. The two vertical restrictions are real since $q=\pm e^{-2\pi t}$. Inversion gives $F(1/\bar z)=\bar z^k\overline{F(z)}$, so on the circle $e^{ik\theta/2}F(e^{i\theta})$ is real. This factor preserves the zeros.

\subsection{A polynomial coordinate and the common zeros}\label{coord}
Choose the unique decomposition
\[
 k=12d+4\alpha+6\beta,\qquad
 \alpha\in\{0,1,2\},\quad\beta\in\{0,1\},\quad d\ge1.
\]
The residues modulo $3$ and $4$ determine $\alpha$ and $\beta$. They record the forced orders at $\rho$ and $i$. Let $E_4$ and $E_6$ be the Eisenstein series of weights $4$ and $6$ for the full modular group, normalized to have constant term one. Put
\[
 \Delta=(E_4^3-E_6^2)/1728,\qquad j=E_4^3/\Delta,\qquad
 g=\Delta^d E_4^\alpha E_6^\beta,\qquad n=d-1 .
\]
Here $\Delta=q+O(q^2)$ is the modular discriminant and $j$ is the classical modular invariant. We use the level-one structure theorem and valence formula \citep[Ch.~VII]{ref-serre}.

\begin{lemma}\label{basis}
We have $d=d_k$, and the forms $h_m(z)=g(z)j(z)^m$, $0\le m\le n$, form a basis of $S_k$. The only possible common zeros in $\delta^*$ are $\rho,i$, with minimum orders $\alpha,\beta$. In the order $\nu=1,2,3$, $j$ maps $\delta_\nu^\circ$ bijectively onto
\[
 I_1=(1728,\infty),\qquad I_2=(-\infty,0),\qquad I_3=(0,1728).
\]
\end{lemma}
\begin{proof}
Since $S_k=\Delta M_{k-12}$ and the graded ring of modular forms is $\CC[E_4,E_6]$, the monomials after factoring out $\Delta E_4^\alpha E_6^\beta$ have degree $d-1$ in $E_4^3,E_6^2$. Replacing $E_6^2$ by $E_4^3-1728\Delta$ gives the asserted span. The expansions $h_m=q^{d-m}+O(q^{d-m+1})$ give linear independence. By valence, $\Delta$ has no zero in $\HH$, and $E_4,E_6$ have simple zeros exactly on the orbits of $\rho,i$, respectively. The element $h_0$ realizes both minimum orders.

On the compactified quotient (see \citep{ref-gunning}), $j$ has a single simple pole at the cusp and therefore degree one. It gives a coordinate on the quotient, with $j(\rho)=0$, $j(i)=1728$. For this description of $j$, see Zagier \citep[Sec.~2.4]{zagier}. The local degrees in $\HH$ are $3,2$ there, and one elsewhere. Real Fourier coefficients and modular invariance make $j$ real on all three arcs. The standard boundary identifications give distinct classes on their interiors. Continuity, injectivity and $j=q^{-1}+O(1)$ give the stated intervals.
\end{proof}

\section{The mean at fixed weight}
\subsection{Reduction to a Gaussian random polynomial}\label{poly}
In the classical Kac model \citep{ref-kac}, the monomial coefficients are independent standard Gaussians. Here the independent Gaussians $a_r$ are the coefficients of $f_k$ in the Petersson orthonormal basis $(F_r^k)$. To count the non-forced real zeros, we pass to the basis of Lemma~\ref{basis} and determine the resulting covariance of the polynomial coefficients. Duke and Jenkins \citep{dj} also use polynomials in $j$ to construct a canonical basis of weakly holomorphic modular forms.

\begin{lemma}[Polynomial representation and coefficient law]\label{coefflaw}
Let $G=(\langle h_\ell,h_m\rangle)_{\ell,m=0}^n$ be the Petersson Gram matrix of the basis $h_m=g j^m$ of Lemma~\ref{basis}, and put $H=G^{-1}$. Then $H$ is real and positive definite, and
\[
 f_k(z)=g(z)P(j(z)),\qquad P(x)=\sum_{m=0}^n b_m x^m,\qquad
 b=(b_0,\ldots,b_n)^\top\sim\mathcal N(0,H).
\]
\end{lemma}
\begin{proof}
Define the change-of-basis matrix $\mathcal C$ by $F_r^k=\sum_{m=0}^n\mathcal C_{mr}h_m$ for $1\le r\le d_k$. The forms $h_n,h_{n-1},\ldots,h_0$ start with $q,q^2,\ldots,q^d$, respectively. Comparing the first $d$ Fourier coefficients gives a triangular system with real coefficients and unit diagonal, so $\mathcal C$ is real. Petersson orthonormality gives $\mathcal C^\top G\mathcal C=I$. Since $\mathcal C$ is invertible, $H=\mathcal C\mathcal C^\top$ is real and positive definite.

Substituting into $f_k=\sum_{r=1}^{d_k}a_rF_r^k$ and factoring out $g$ gives $f_k=gP(j)$ with $b_m=\sum_{r=1}^{d_k}\mathcal C_{mr}a_r$. Thus $b=\mathcal C a$, where $a=(a_1,\ldots,a_{d_k})^\top$ is standard Gaussian. It follows that $b$ is centred Gaussian with covariance $\mathcal C\mathcal C^\top=H$.
\end{proof}

Recall that $\Nr(f_k)$ counts distinct zeros on $\delta^*$. Ghosh and Sarnak \citep[p.~465]{ref-ghosh} count zeros with multiplicities. For comparison, let $N_{\mathrm{ord}}(f_k)$ count the same zeros on $\delta^*$ with their orders of vanishing in $\HH$.

\begin{proposition}[Reduction to real roots]\label{counts}
Almost surely, the polynomial $P$ of Lemma~\ref{coefflaw} has degree $n$, has only simple roots and satisfies $P(0)P(1728)\ne0$. All zeros of $f_k$ in $\HH$ outside the elliptic orbits are then simple. If $Z$ is the number of real roots of $P$ and $e_k=\mathbf1_{\{\alpha>0\}}+\beta$, then almost surely
\[
 \Nr(f_k)=Z+e_k,\qquad N_{\mathrm{ord}}(f_k)=Z+\alpha+\beta .
\]
\end{proposition}
\begin{proof}
Since $H$ is positive definite, $b$ has a density on $\R^{n+1}$. Each of $b_n$, $P(0)$ and $P(1728)$ vanishes only on a proper hyperplane. For $n\ge2$ the discriminant is a nonzero polynomial in $b$ and hence vanishes with probability zero. The cases $n=0,1$ are immediate.

Away from the elliptic orbits, $g$ is nonzero and $j$ is locally invertible, so every zero of $gP(j)$ there is simple. By Lemma~\ref{basis}, $j$ maps the zeros of $f_k$ on the open arcs bijectively onto the real roots of $P$. Since $P(j)$ is nonzero at $\rho$ and $i$, the orders of $f_k$ there are precisely $\alpha$ and $\beta$, respectively. Each endpoint contributes to the distinct count only if its order is positive. This gives the two formulas.
\end{proof}

\subsection{From spherical length to a finite integral}
Taking expectations in Proposition~\ref{counts} gives $\E\Nr(f_k)=e_k+\E Z$. To compute $\E Z$ for the covariance matrix $H$, we use the Edelman--Kostlan formula \citep[Thm.~3.1]{ref-edelman-zeros}.

For a nonvanishing real-analytic evaluation vector $r(t)\in\R^{d_k}$, the zeros of $a^\top r(t)$ correspond to intersections of $R=r/\|r\|$ with the hyperplane normal to $a$. Its normal direction is uniform by rotational invariance. The formula gives the expected count on an interval $J$ as $\pi^{-1}\int_J\|R'(t)\|\,dt$. The factor $1/\pi$ normalizes spherical length. Each distinct parameter value contributes once, even when a curve revisits the same point. Proposition~\ref{counts} settles holomorphic multiplicity separately.

To compute this length, differentiate $R=r/\|r\|$. Since
$(d/dt)\|r\|=r^\top r'/\|r\|$, we obtain
\[
 R'=\frac{r'}{\|r\|}-\frac{r^\top r'}{\|r\|^3}\,r
    =\frac{1}{\|r\|}\left(r'-\frac{r^\top r'}{\|r\|^2}\,r\right).
\]
The vector in parentheses is the component of $r'$ perpendicular to $r$.
Taking its squared norm and dividing by $\|r\|^2$ gives
\begin{equation}\label{speed}
 \|R'\|^2=\frac{\|r\|^2\|r'\|^2-(r^\top r')^2}{\|r\|^4}
 =\left.\partial_s\partial_t\log(r(s)^\top r(t))\right|_{s=t}.
\end{equation}
The logarithm is taken locally near the diagonal where the inner product is positive. For a constant direction the speed and the expected count are both zero.

\begin{samepage}
\begin{theorem}[The mean in the modular coordinate]\label{finite}
Let $H=G^{-1}$ be as in Lemma~\ref{coefflaw}. For $x\in\R$, set $p=p(x)=(1,x,\ldots,x^n)^\top$ and $p'=dp/dx$. Define
\[
 A=p^\top Hp,\quad B=p^\top Hp',\quad C=p'^\top Hp',\quad D=AC-B^2.
\]
Then
\begin{equation}\label{mean}
 \E\Nr(f_k)=e_k+\frac1\pi\int_{\R}\frac{\sqrt{D(x)}}{A(x)}\,dx .
\end{equation}
Restricting the integral, including its factor $1/\pi$, to $I_\nu$ gives the open-arc mean. For $n\ge1$, $D>0$ on $\R$.
\end{theorem}
\end{samepage}
\begin{proof}
With $\mathcal C$ as in the proof of Lemma~\ref{coefflaw}, we have $P(x)=a^\top \mathcal C^\top p(x)$. Take $r=\mathcal C^\top p$ in \eqref{speed}. The three inner products are $A,B,C$ by $\mathcal C\mathcal C^\top=H$. For $n\ge1$ the first two coordinates make $p,p'$ independent, so their Gram determinant in the $H$ inner product is positive. Apply the length formula first on compact subintervals and exhaust each $I_\nu$ by monotone convergence. The counts are bounded by $n$ almost surely. For $n=0$ the integral vanishes. Proposition~\ref{counts} supplies the endpoint term in \eqref{mean}.
\end{proof}

For $d_k=1$ the weights $12,16,18,20,22,26$ give distinct counts $0,1,1,1,2,2$, respectively. For $d_k=2$, the polynomial $P$ is linear almost surely, so $Z=1$. More generally, conjugate pairing gives
\[
 e_k+(n\bmod 2)\le\E\Nr(f_k)\le e_k+n .
\]
Both inequalities are strict for $n\ge2$. Polynomials of degree $n$ with simple roots realizing either extreme have open neighbourhoods with that same count, and each has positive probability.

\subsection{Real zero intensity on the three geodesics}
The coordinate $j$ puts all three arcs on a single real line. To ask how many zeros lie above a prescribed height, it is useful to keep the original geodesic parameter. We first relate the two parametrizations, then derive a common Fourier expression for the density.

Write $F=(F_1^k,\ldots,F_{d_k}^k)^\top$, let $c_m=(c_m^1,\ldots,c_m^{d_k})^\top$ collect the $m$th Fourier coefficients, and set
\[
 r_1(t)=F(it),\quad r_2(t)=F(1/2+it),\quad
 r_3(\theta)=e^{ik\theta/2}F(e^{i\theta}),\quad R_\nu=r_\nu/\|r_\nu\|.
\]
Let $z_\nu(t)$ denote the corresponding point on $\delta_\nu^\circ$, with $t=\theta$ on the circle, and put $x_\nu(t)=j(z_\nu(t))$.

\begin{lemma}[Change of parameter]\label{change}
On each open arc the normalized speed satisfies
\[
 \|R_\nu'(t)\|=|x_\nu'(t)|\,\frac{\sqrt{D(x_\nu(t))}}{A(x_\nu(t))}.
\]
\end{lemma}
\begin{proof}
Using the change of basis from Lemma~\ref{coefflaw}, we obtain $r_\nu(t)=s_\nu(t)\mathcal C^\top p(x_\nu(t))$, where $s_\nu=g(z_\nu(t))$ on the verticals and $s_3=e^{ik\theta/2}g(e^{i\theta})$ on the circle. Since $g=h_0$ has real Fourier coefficients and no interior zero, each $s_\nu$ is real and has constant nonzero sign. Normalization removes its magnitude. The chain rule and the speed calculation in Theorem~\ref{finite} give the result.
\end{proof}

Set
\[
 V_j(q)=\sum_{m\ge1}c_m^j q^m,\qquad
 W_j(q)=q\,\frac{dV_j}{dq}=\sum_{m\ge1}m c_m^j q^m ,
 \qquad 1\le j\le d_k .
\]
Write $V=(V_j)_j$ and $W=(W_j)_j$ as column vectors. For an interval $J$ in the open parameter range of $\delta_\nu$, let $N_\nu(J)$ count the distinct zeros of $f_k(z_\nu(t))$ with $t\in J$.

\begin{theorem}[Fourier formula for the real zero count]\label{arcmain}
The expected count on any such interval is
$\E N_\nu(J)=\pi^{-1}\int_J\|R_\nu'(t)\|\,dt$,
where, at $q=e^{2\pi i z_\nu(t)}$,
\begin{equation}\label{fourier}
 \|R_\nu'\|^2=4\pi^2
 \frac{\displaystyle\sum_{1\le i<j\le d_k}|V_i W_j-V_j W_i|^2}
 {\displaystyle\left(\sum_{j=1}^{d_k}|V_j|^2\right)^2},
 \qquad \nu=1,2,3 .
\end{equation}
The full mean is
\begin{equation}\label{arcs}
 \E\Nr(f_k)=e_k+\frac1\pi\left(
 \int_1^\infty\|R_1'\|\,dt+
 \int_{\sqrt3/2}^\infty\|R_2'\|\,dt+
 \int_{\pi/3}^{\pi/2}\|R_3'\|\,d\theta\right).
\end{equation}
All three integrals converge. The term $e_k$ counts each forced elliptic zero once.
\end{theorem}
\begin{proof}
By Lemma~\ref{basis}, the zeros counted by $N_\nu(J)$ correspond to real roots of $P$ in $x_\nu(J)$. Applying the proof of Theorem~\ref{finite} on this interval and changing variables by Lemma~\ref{change} gives the local mean. Exhausting each open arc by compact subarcs gives convergent integrals since the total number of non-forced real zeros is at most $n$ almost surely. Adding the forced zeros from Proposition~\ref{counts} gives the full mean. We now derive the speed formula \eqref{fourier} for the three integrands in \eqref{arcs}.

For real vectors $u,v\in\R^{d_k}$, Lagrange's identity reads
\[
 \left(\sum_{i=1}^{d_k}u_i^2\right)\left(\sum_{j=1}^{d_k}v_j^2\right)
 -\left(\sum_{i=1}^{d_k}u_iv_i\right)^2
 =\sum_{1\le i<j\le d_k}(u_iv_j-u_jv_i)^2 .
\]
Indeed, the diagonal terms cancel, and pairing the terms indexed by $(i,j)$ and $(j,i)$ gives one square for each $i<j$. With $u=r_\nu$ and $v=r_\nu'$, the left-hand side is precisely the numerator in \eqref{speed}.

Termwise differentiation is justified by local uniform convergence inside $|q|<1$.
On $\delta_1$ and $\delta_2$ we have $q=e^{-2\pi t}$ and $q=-e^{-2\pi t}$, respectively. In both cases $dq/dt=-2\pi q$, so $r_\nu=V$ and $r_\nu'=-2\pi W$. Each minor is therefore $-2\pi(V_iW_j-V_jW_i)$.

On $\delta_3$, put $z=e^{i\theta}$. Since $dq/d\theta=-2\pi zq$, differentiating the real restriction gives
\[
 r_3=e^{ik\theta/2}V,\qquad
 r_3'=e^{ik\theta/2}\left(\frac{ik}{2}V-2\pi zW\right).
\]
The derivative of the phase contributes a term parallel to $V$. To see why this term disappears, we expand a single minor for $i<j$.
\[
\begin{aligned}
 r_{3,i}r_{3,j}'-r_{3,j}r_{3,i}'
 &= e^{ik\theta}\left[
 V_i\left(\frac{ik}{2}V_j-2\pi zW_j\right)
 -V_j\left(\frac{ik}{2}V_i-2\pi zW_i\right)\right]\\
 &=-2\pi z e^{ik\theta}(V_iW_j-V_jW_i).
\end{aligned}
\]
The left-hand side is real, so its square equals its squared modulus. Since $|ze^{ik\theta}|=1$, this square is $4\pi^2|V_iW_j-V_jW_i|^2$, just as on the vertical lines. Also $\|r_\nu\|^2=\sum_j|V_j|^2$ on every arc. Substitution into \eqref{speed} gives \eqref{fourier}.
\end{proof}

\section{The two vertical tails}\label{vertical}
In the independent Fourier model of Ghosh and Sarnak \citep{ref-ghosh}, multiplying the $m$th Gaussian coefficient by $(-1)^m$ preserves the joint law. The two vertical restrictions therefore have identical zero statistics over any common height interval. In our ensemble the $m$th Fourier coefficient is $a^\top c_m$, so the covariance of modes $m$ and $\ell$ is $c_m^\top c_\ell$. The same sign change preserves the Gaussian law precisely when this covariance vanishes for every pair of opposite parity.

At the same height $t$, the two vertical lines have opposite Fourier parameters $q=\pm e^{-2\pi t}$. In Theorem~\ref{arcmain} this sign change is the only difference between their densities. Expanding a single function at $q=0$ will therefore identify which terms agree and which cancel.

For $Y>1$, let $\mathcal{T}_+(Y)=\E N_1((Y,\infty))$ and $\mathcal{T}_-(Y)=\E N_2((Y,\infty))$ denote the expected counts above height $Y$ on the two verticals. Put $Q=e^{-2\pi Y}$ and write
\[
 U(s)=\sum_{m\ge1}c_m s^{m-1}=u+sv+s^2w+\cdots,\qquad
 h(s)=\frac{\|U(s)\wedge U'(s)\|}{\|U(s)\|^2}.
\]
Here $u=c_1$, $v=c_2$, $w=c_3$. We identify $u\wedge v$ with $(u_i v_j-u_j v_i)_{i<j}$ and use Euclidean inner products and norms for these vectors and the $c_m$. Since $V=qU(q)$ and $W=qU(q)+q^2U'(q)$, we have $V\wedge W=q^3 U(q)\wedge U'(q)$. Thus \eqref{fourier} gives $\|R_\nu'(t)\|=2\pi s h(\pm s)$ for $s=e^{-2\pi t}$. Changing variables in the local mean gives
\begin{equation}\label{tailint}
 \mathcal{T}_\pm(Y)=\pi^{-1}\int_0^Q h(\pm s)\,ds .
\end{equation}

\begin{theorem}[The first two terms of the cusp tails]\label{tails}
If $d_k\ge2$, put
\[
 L=\frac{\|u\wedge v\|}{\|u\|^2},\qquad
 M=\frac{\langle u\wedge v,u\wedge w\rangle}{\|u\wedge v\|\|u\|^2}
        -L\frac{\langle u,v\rangle}{\|u\|^2}.
\]
Then $L>0$ and, as $Y\to\infty$ at fixed weight,
\[
 \mathcal{T}_\pm(Y)=\frac{LQ\pm MQ^2}{\pi}+O_k(Q^3),\qquad
 \mathcal{T}_+(Y)-\mathcal{T}_-(Y)=\frac{2MQ^2}{\pi}+O_k(Q^4).
\]
Moreover $L^2$ is the variance of $\lambda_j(2)$ under the probabilities $(c_1^j)^2/\|u\|^2$.
\end{theorem}
\begin{proof}
The forms $h_n,h_{n-1}$ start with $q,q^2$ respectively. Thus the first two coefficient functionals have rank two in every basis, so $u\wedge v\ne0$. The function $h$ is real analytic near zero. The expansions
\[
 U\wedge U'=u\wedge v+2s\,u\wedge w+O_k(s^2),\qquad
 \|U\|^2=\|u\|^2+2s\langle u,v\rangle+O_k(s^2)
\]
give $h(0)=L$, $h'(0)=2M$. Integrate in \eqref{tailint}, using $h(s)-h(-s)=4Ms+O_k(s^3)$ for the difference. Finally substitute $v_j=u_j\lambda_j(2)$ into $L^2=\|v\|^2/\|u\|^2-\langle u,v\rangle^2/\|u\|^4$.
\end{proof}

The endpoint behaviour also determines the infima of the squared speeds considered in \citep[Sec.~4.2]{ozkan2024real}. We compute them directly from the two representations of the density.

\begin{corollary}
For each of the three parametrizations in \eqref{arcs},
$\inf_{\delta_\nu^\circ}\|R_\nu'\|^2=0$. For $d_k\ge2$ the infimum is never attained in the interior.
\end{corollary}
\begin{proof}
On the verticals the speed is $2\pi s h(\pm s)$ with $s=e^{-2\pi t}$ and tends to zero. On the circle the derivative of $j$ vanishes at both elliptic endpoints by the local degrees in Lemma~\ref{basis}, while $\sqrt D/A$ stays bounded. Interior positivity follows from Theorem~\ref{finite} and absence of ramification there. In dimension one the speed vanishes identically.
\end{proof}

\subsection{Explicit bounds for the omitted tails}
Theorem~\ref{tails} describes the limit as $Y\to\infty$. To choose a finite cutoff in \eqref{arcs}, we need to bound the expected number of zeros omitted above that height. We do this by controlling both factors in the quotient defining $h$.

With $U$, $u=c_1$ and $v=c_2$ as in Section~\ref{vertical}, fix $Y>1$, put $Q=e^{-2\pi Y}$ and set
\[
 S=\sum_{m\ge2}\|c_m\|Q^{m-1},\qquad
 B_*=\sum_{m\ge3}(m-1)\|c_m\|Q^{m-2},\qquad
 W_*=S\|v\|+(\|u\|+S)B_* .
\]
These sums converge by absolute convergence of the Fourier series and its derivative inside the unit disc.

\begin{proposition}[Explicit bounds for the vertical tails]\label{tailbounds}
If $S<\|u\|$, then for either sign,
\[
 \frac{Q(\|u\wedge v\|-W_*)_+}{\pi(\|u\|+S)^2}
 \le \mathcal{T}_\pm(Y)\le
 \frac{Q(\|u\wedge v\|+W_*)}{\pi(\|u\|-S)^2},
 \qquad x_+=\max\{x,0\}.
\]
\end{proposition}
\begin{proof}
For $|s|\le Q$, the series for $U$ gives $\|U(s)-u\|\le S$ and $\|U'(s)-v\|\le B_*$. In particular,
$0<\|u\|-S\le\|U(s)\|\le\|u\|+S$. Lagrange's identity in the proof of Theorem~\ref{arcmain} gives $\|a\wedge b\|^2=\|a\|^2\|b\|^2-\langle a,b\rangle^2$ for real vectors. Hence, suppressing $s$,
\[
 \|U\wedge U'-u\wedge v\|
 =\|(U-u)\wedge v+U\wedge(U'-v)\|
 \le S\|v\|+(\|u\|+S)B_* .
\]
The reverse triangle inequality now bounds $\|U\wedge U'\|$ between $(\|u\wedge v\|-W_*)_+$ and $\|u\wedge v\|+W_*$. Divide by $\|U\|^2$ using the bounds above and integrate over $0\le s\le Q$ in \eqref{tailint}.
\end{proof}

At fixed weight, $S,B_*=O_k(Q)$ by their power series, so $W_*=O_k(Q)$ and the hypothesis eventually holds. For $d_k\ge2$, Theorem~\ref{tails} gives $L>0$. Both bounds are then $LQ/\pi+O_k(Q^2)$, recovering the exact leading term. For $d_k=1$ the two counts already vanish almost surely.

\noindent\textit{Evaluating the bounds from finitely many modes.}
It suffices to replace $S,B_*$ by upper bounds, recomputing $W_*$ and checking that the upper bound for $S$ is less than $\|u\|$. Indeed this decreases the lower bound and increases the upper bound. To control the remainders, normalize each eigenform by its first coefficient. At level one, Deligne's theorem \citep[Thm.~8.2]{deligne} gives modulus $p^{(k-1)/2}$ for both roots $\xi,\zeta$ of $X^2-\lambda_j(p)X+p^{k-1}$ at each prime $p$. The Hecke relations \citep[Ch.~VII, Eqs.~(79)--(80)]{ref-serre} give
\[
 \lambda_j(p^a)=\sum_{b=0}^a\xi^b\zeta^{a-b}
\]
for $a\ge0$: the sum has initial values $1,\lambda_j(p)$ and satisfies the same recurrence $s_{a+2}=\lambda_j(p)s_{a+1}-p^{k-1}s_a$ as the eigenvalues. The relations also give multiplicativity for coprime indices. Thus $|\lambda_j(m)|\le\tau(m)m^{(k-1)/2}$, where $\tau(m)$ counts positive divisors. Pairing divisors about $\sqrt m$ gives $\tau(m)\le2\sqrt m$. Since $c_m^j=c_1^j\lambda_j(m)$, we obtain $\|c_m\|\le2\|u\|m^{k/2}$.

Let $S_N,B_{*,N}$ denote the sums through $m=N\ge2$. Choose $N$ large enough that $r=Q(1+1/(N+1))^{k/2+1}<1$, which is possible since $r\to Q<1$. Replacing $m-1$ by $m$ in the derivative bound, the ratios of successive majorants are at most $r$ for $m\ge N+1$. Summing the two geometric majorants yields
\[
 0\le S-S_N\le\frac{2\|u\|(N+1)^{k/2}Q^N}{1-r},\qquad
 0\le B_*-B_{*,N}\le\frac{2\|u\|(N+1)^{k/2+1}Q^{N-1}}{1-r}.
\]
The weight dependence matters here. For instance, the bound with $\tau(2)=2$ gives $L\le\|v\|/\|u\|\le \sqrt{2}\,2^{k/2}$. Even for the leading term this estimate involves $2^{k/2}Q$, so the smallness of $Q$ alone does not give a uniform estimate in $k$. For fixed $k,Y$ both remainders tend to zero, so the upper bounds eventually verify $S<\|u\|$ whenever this strict inequality holds.

\section{Convergent bounds for the full mean}\label{bounds}
To avoid a cutoff on the real line, use two charts on $[-1,1]$,
\[
 p_0(t)=(1,t,\ldots,t^n)^\top,\qquad p_1(t)=(t^n,t^{n-1},\ldots,1)^\top.
\]
For $t\ne0$ we have $p_1(t)=t^n p(1/t)$. The factor $t^n$ leaves the normalized speed unchanged on either side of zero. Form $A_i,D_i$ from $p_i$ as in Theorem~\ref{finite}. For $n\ge1$ both charts have independent value and derivative vectors, including at zero. Thus $A_i,D_i$ have positive minima. Changing variables separately on $x<-1$ and $x>1$ absorbs the absolute Jacobian into the speed. Thus the integral in \eqref{mean} is $\sum_{i=0}^1\int_{-1}^1\sqrt{D_i(t)}/A_i(t)\,dt$.

We apply the classical range enclosure property of Bernstein coefficients \citep[Eqs.~(4)--(5)]{titi2017} separately to the two polynomials in each density. For related enclosures on complex rectangles, see \citep{titi}. Keeping a positive lower bound for the denominator then allows us to enclose the integral.

\begin{theorem}[Convergent bounds for the mean]\label{bern}
For $n\ge1$, partition each chart $i=0,1$ into intervals $J$ of length $|J|$. Write $A_{i,J}^-,A_{i,J}^+$ for the least and greatest Bernstein coefficients of $A_i$ on $J$ and similarly for $D_i$, using the degree of each polynomial. Whenever all $A_{i,J}^->0$,
\[
 e_k+\frac1\pi\sum_{i,J}|J|\frac{\sqrt{(D_{i,J}^-)_+}}{A_{i,J}^+}
 \le\E\Nr(f_k)\le
 e_k+\frac1\pi\sum_{i,J}|J|\frac{\sqrt{D_{i,J}^+}}{A_{i,J}^-}.
\]
For fixed $H,n$ the test holds on sufficiently fine partitions and the gap is $O_{H,n}(\max_J |J|)$.
\end{theorem}
\begin{proof}
For a polynomial $P$ of degree at most $m$ on $J=[a,a+s]$, set $\xi_r=s^r P^{(r)}(a)/r!$. In the basis $\binom mj u^j(1-u)^{m-j}$ on $0\le u\le1$, the coefficients of $P(a+su)$ are
\[
 \eta_j=\sum_{r=0}^j \xi_r\binom jr/\binom mr,\quad 0\le j\le m,
\]
by expanding $u^r(u+1-u)^{m-r}$. The basis is nonnegative and sums to one, so its coefficient extremes enclose the range. This proves the bounds. For fixed degree, boundedness of the derivatives on $[-1,1]$ gives $\eta_j=P(a)+O_P(s)$ uniformly in $a,j$. Eventually all coefficient ranges lie in compact positive intervals, where $(A,D)\mapsto\sqrt D/A$ is Lipschitz. Summing the local errors $O_{H,n}(s^2)$ proves the rate.
\end{proof}

\subsection{Obtaining the matrix from Fourier data}\label{matrix}
Theorem~\ref{bern} requires $H=G^{-1}$, whereas the basis in Lemma~\ref{basis} gives us Fourier coefficients. We first use these coefficients to approximate $G$ and its inverse. We then show how the resulting uncertainty in $H$ affects the bounds for the mean. All matrix norms below are Euclidean operator norms unless indicated otherwise.

\begin{proposition}[Approximation of the Petersson Gram matrix]\label{gram}
For fixed admissible $k$ and any rational $\varepsilon>0$, one can compute a rational symmetric positive definite matrix $G_0$ from finitely many Fourier coefficients of $h_0,\ldots,h_n$ and the explicit bounds below, with
\[
 \|G-G_0\|<\varepsilon,\qquad \|H-H_0\|<\varepsilon,\qquad H_0=G_0^{-1}.
\]
More precisely, if $\|G-G_0\|\le\eta$ and $\eta\|H_0\|<1$, then
\[
 \|H-H_0\|\le \frac{\eta\|H_0\|^2}{1-\eta\|H_0\|}.
\]
\end{proposition}
\begin{proof}
Let $G^{(N)}$ be the matrix obtained by truncating each $h_m$ after $q^N$ in the Petersson integral over the standard fundamental domain. We split the error in each entry as
\[
 |G_{\ell m}-(G_0)_{\ell m}|\le
 \underbrace{|G_{\ell m}-G^{(N)}_{\ell m}|}_{\text{Fourier truncation}}
 +\underbrace{|G^{(N)}_{\ell m}-(G_0)_{\ell m}|}_{\text{numerical integration}} .
\]
We bound these terms in turn and then determine how accurately we need to compute the entries to control the inverse.

\emph{Step 1. Fourier truncation.}
The domain extends to infinity, so we keep track of the decay of the omitted terms as $y$ increases. Write $y_*=\sqrt3/2$ and $q_0=e^{-2\pi y_*}$. On the standard fundamental domain $y\ge y_*$, so $|q|\le q_0$. Choose a rational $R$ with $q_0<R<1$. The normalized Eisenstein series of Section~\ref{coord} have the expansions \citep[Ch.~VII, examples following Eq.~(34)]{ref-serre}
\[
 E_4=1+240\sum_{r\ge1}\sigma_3(r)q^r,\qquad
 E_6=1-504\sum_{r\ge1}\sigma_5(r)q^r,
\]
where $\sigma_s(r)=\sum_{a\mid r,\,a>0}a^s$ and our $E_4,E_6$ are denoted by $E_2,E_3$ in that reference. Since $\sigma_s(r)\le r^{s+1}$ for $s\ge0$, the sums of absolute coefficients weighted by $R^r$ are bounded respectively by
\[
 B_4(R)=1+240\sum_{r\ge1}r^4R^r,\qquad
 B_6(R)=1+504\sum_{r\ge1}r^6R^r.
\]
The two series on the right can be evaluated by applying $R\,d/dR$ four or six times to $R/(1-R)$. For a product of series, the triangle inequality for the Cauchy product bounds the weighted sum by the product of the two weighted sums. Thus, writing $h_m=\sum_{r\ge1}a_{m,r}q^r=\Delta^{d-m}E_4^{\alpha+3m}E_6^\beta$ and using $1728\Delta=E_4^3-E_6^2$, we get
\[
 \sum_{r\ge1}|a_{m,r}|R^r\le M_m:=
 \left(\frac{B_4(R)^3+B_6(R)^2}{1728}\right)^{d-m}
 B_4(R)^{\alpha+3m}B_6(R)^\beta .
\]
Let $h_{m,N}$ denote the truncation of $h_m$ through $q^N$, $N\ge1$, and put $\vartheta=q_0/R<1$. For $r\ge N+1$ we have $(|q|/R)^r\le (|q|/R)\vartheta^N$. Since every series starts at a positive power, this yields
\[
 \max\{|h_m|,|h_{m,N}|\}\le M_m |q|/R,\qquad
 |h_m-h_{m,N}|\le M_m(|q|/R)\vartheta^N .
\]
The factor $|q|$ in each estimate gives the decay needed to integrate the product error. Indeed, adding and subtracting $h_{\ell,N}\overline{h_m}$ gives
\[
 |h_\ell\overline{h_m}-h_{\ell,N}\overline{h_{m,N}}|
 \le |h_\ell-h_{\ell,N}|\,|h_m|+|h_{\ell,N}|\,|h_m-h_{m,N}|
 \le 2 M_\ell M_m R^{-2}\vartheta^N e^{-4\pi y}.
\]
The horizontal width is at most one. Extending the vertical integral to $y>0$ yields
\[
 |G_{\ell m}-G^{(N)}_{\ell m}|
 \le \frac{2M_\ell M_m}{R^2}\,\vartheta^N
 \frac{(k-2)!}{(4\pi)^{k-1}} .
\]

\emph{Step 2. Numerical integration.}
The preceding bound tends to zero geometrically. We now fix $N$ and reduce the calculation of $G^{(N)}$ to integration over a bounded interval. The coefficients $a_{m,r}$ through $r=N$ are rational and obtained by finite series multiplication. The lower boundary is $y=b(x)=\sqrt{1-x^2}$ for $|x|\le1/2$. Integrate first in $y$ and use symmetry in $x$ to cancel the imaginary parts. Then
\[
 G^{(N)}_{\ell m}=\sum_{r,s=1}^N a_{\ell,r}a_{m,s}
 \int_{-1/2}^{1/2}\cos(2\pi(r-s)x)\,J_{2\pi(r+s)}(b(x))\,dx,
\]
where, by repeated integration by parts \citep[Eq.~(8.4.8)]{nist},
\[
 J_c(b)=\int_b^\infty y^{k-2}e^{-cy}\,dy
 =\frac{(k-2)!}{c^{k-1}}e^{-cb}\sum_{j=0}^{k-2}\frac{(cb)^j}{j!},\qquad c>0.
\]
To control the midpoint rule, we bound the derivative of each integrand. For $c=2\pi(r+s)$ the absolute value of this derivative is at most
\[
 K_{rs}=2\pi|r-s|\frac{(k-2)!}{c^{k-1}}+1.
\]
Indeed $J_c(b)\le J_c(0)$, $|b'|\le1/\sqrt3$ and $|J_c'(b)|=b^{k-2}e^{-cb}\le1$ on this boundary. On a cell of length $s_0$ the midpoint error is at most $K_{rs}s_0^2/4$, by integrating the distance to the midpoint. Hence $N_x$ equal cells give an entrywise quadrature error at most
\[
 \frac{1}{4N_x}\sum_{r,s=1}^N |a_{\ell,r}a_{m,s}|K_{rs}.
\]
For fixed $N,N_x$ the remaining finite sums admit rational enclosures of arbitrary precision by interval arithmetic \citep[Chs.~2--3]{moore}. For example, use bisection for square roots, the alternating arctangent series at one for $\pi/4$, and Taylor polynomials with remainder bounds for exponential and cosine on bounded intervals. For any rational $\delta>0$, choose $N$ to make the truncation error less than $\delta/3$ in every entry. With this $N$ fixed, choose $N_x$ to make the quadrature error less than $\delta/3$ and evaluate the sums to within $\delta/3$.

\emph{Step 3. Controlling the inverse.}
Take the rational midpoints of the enclosures for the quadrature sums and copy the upper triangle to the lower to form $G_0$. Each entry error is at most $\delta$. To pass to the operator norm, we use the Frobenius norm, the square root of the sum of squared entries. Thus
$\|G-G_0\|\le\|G-G_0\|_{\rm F}\le d_k\delta=:\eta$.
As $\delta\downarrow0$, $G_0$ is eventually positive definite since $G$ is, and its inverse stays bounded by continuity. Positive definiteness can be checked exactly by testing positivity of the leading principal minors (Sylvester's criterion). For such $G_0$, the identity $H-H_0=H_0(G_0-G)H$ gives
\[
 \|H-H_0\|\le\eta\|H_0\|\bigl(\|H_0\|+\|H-H_0\|\bigr).
\]
Rearrangement proves the stated estimate. For a rational stopping test one may replace $\|H_0\|$ throughout by $d_k\max_{i,j}|(H_0)_{ij}|$. This stays bounded as $G_0\to G$, so both errors eventually fall below $\varepsilon$.
\end{proof}

We can now approximate $H$. To bound the mean, we still need to know how much the density $\sqrt{AC-B^2}/A$ changes when $H$ is replaced by $H_0$. A direct estimate of the difference $AC-B^2$ can lose precision when its two terms are close. Instead, we compare the densities through a minimum of quadratic forms.

\begin{corollary}[Effective approximation of the mean]\label{effective}
For each fixed admissible $k$ and rational $\varepsilon>0$, finitely many Fourier coefficients of the basis in Lemma~\ref{basis} suffice to compute rational bounds
\[
 L_{k,\varepsilon}\le\E\Nr(f_k)\le U_{k,\varepsilon},\qquad
 U_{k,\varepsilon}-L_{k,\varepsilon}<\varepsilon .
\]
\end{corollary}
\begin{proof}
For $n=0$ the mean equals $e_k$. Suppose $n\ge1$. We first compare the quadratic forms defined by $H$ and $H_0$, then transfer the comparison to the two chart integrals. With the notation of Proposition~\ref{gram}, set $\rho_0=\eta d_k\max_{i,j}|(H_0)_{ij}|$. This rational upper bound for $\eta\|H_0\|$ tends to zero as $\delta\downarrow0$, since $H_0\to H$. Refine the approximation until $\rho_0<1$. Write $X\preceq Y$ if $v^\top Xv\le v^\top Yv$ for every real vector $v$. The smallest eigenvalue of $G_0$ is $1/\|H_0\|$. Thus $|v^\top(G-G_0)v|\le\eta\|v\|^2\le\rho_0 v^\top G_0v$, whence
\[
 (1-\rho_0)G_0\preceq G\preceq(1+\rho_0)G_0,
 \qquad \frac{H_0}{1+\rho_0}\preceq H\preceq\frac{H_0}{1-\rho_0}.
\]
The second comparison follows from $v^\top X^{-1}v=\max_w(2v^\top w-w^\top Xw)$ for positive definite $X$, by completing the square.

For either chart let $p=p_i(t)$ and let $\psi_X$ denote $\sqrt D/A$ formed with $X$ in place of $H$. Minimizing a scalar quadratic gives the Schur complement identity (cf.\ \citep[Appendix~A.5.5]{boyd})
\[
 \psi_X(t)^2=\frac{\min_{a\in\R}(p'-ap)^\top X(p'-ap)}{p^\top Xp},
\]
since the minimum is $C-B^2/A$ at $a=B/A$. The comparison holds for every $a$, so taking minima preserves both inequalities for the numerator. Applying the same comparison to the denominator in the opposite direction gives a factor $(1+\rho_0)/(1-\rho_0)$ for the squared speed and its reciprocal for the lower bound. Therefore
\[
 \kappa^{-1}\psi_{H_0}\le\psi_H\le\kappa\psi_{H_0},\qquad
 \kappa=\sqrt{\frac{1+\rho_0}{1-\rho_0}} .
\]
It remains to integrate these bounds. The proof of Theorem~\ref{bern} uses only positive definiteness. Apply it with $H_0$ to bound the sum of its two chart integrals divided by $\pi$, excluding $e_k$, between $l_0$ and $u_0$. Since the forced count is unchanged, we obtain
\[
 e_k+\kappa^{-1}l_0\le\E\Nr(f_k)\le e_k+\kappa u_0 .
\]

We can now choose the two accuracies separately. The width of this interval is
\[
 \underbrace{\kappa(u_0-l_0)}_{\text{partition error}}
 +\underbrace{(\kappa-\kappa^{-1})l_0}_{\text{matrix contribution}} .
\]
By Proposition~\ref{counts}, $Z\le n$ almost surely, so $0\le l_0\le\kappa n$. The second term is therefore at most $(\kappa^2-1)n$, independently of the partition. First use Proposition~\ref{gram} to make this bound less than $\varepsilon/3$. Then keep $H_0$ fixed and refine the partition until $\kappa(u_0-l_0)<\varepsilon/3$.

We use successive bisections of $[-1,1]$ on each chart, so all partition endpoints are rational. Since $H_0$ is also rational, the Bernstein coefficients are rational, so their signs can be checked exactly. The matrix test involves only rational numbers. At each partition satisfying the positivity test, enclose $\kappa(u_0-l_0)$ in a rational interval of width less than $\varepsilon/6$ by enclosing square roots and $\pi$. Stop if its upper endpoint is below $\varepsilon/3$ and bisect again otherwise. This test succeeds once the partition error is below $\varepsilon/6$. Rounding the final endpoints outwards with combined error below $\varepsilon/3$ gives the required rational bounds.
\end{proof}

For each fixed weight, Corollary~\ref{effective} guarantees that any prescribed accuracy can be reached in finitely many steps. The condition $\eta\|H_0\|<1$ is equivalent to $\eta<\lambda_{\min}(G_0)$. Thus, when the smallest eigenvalue of $G_0$ is close to zero, the test may require a very accurate approximation of $G$.

\section{An example at weight 36}\label{example}
At weight $36$ there are no forced elliptic zeros and the random polynomial is quadratic. We first give a second formula for the mean that applies whenever $d_k=3$. It uses the discriminant in place of the zero density.

\begin{corollary}[The case $d_k=3$]\label{three}
Let $H=L_H L_H^\top$ and let $\lambda_1,\lambda_2,-\mu$ be the eigenvalues of the quadratic form $b_1^2-4b_0b_2$ in $a$ after the substitution $b=L_Ha$, with $\lambda_1,\lambda_2,\mu>0$. Put $\ell(\phi)=\lambda_1\cos^2\phi+\lambda_2\sin^2\phi$. Then
\[
 \E\Nr(f_k)-e_k=2\Pr(b_1^2>4b_0b_2)
 =\frac1\pi\int_0^{2\pi}\sqrt{\frac{\ell(\phi)}{\ell(\phi)+\mu}}\,d\phi .
\]
\end{corollary}
\begin{proof}
By Proposition~\ref{counts} the quadratic has either zero or two real roots almost surely, according to the sign of its discriminant. Since $b$ has the law of $L_Ha$, Sylvester's law of inertia gives the stated signs. In an orthonormal eigenbasis, $a/\|a\|$ is uniform on the unit sphere. Its height $t$ along the negative eigendirection and longitude $\phi$ have joint density $1/(4\pi)$ on $[-1,1]\times[0,2\pi)$. The discriminant is positive precisely when $(1-t^2)\ell(\phi)>\mu t^2$. Integrating first in $t$ proves the formula.
\end{proof}

\subsection{Enclosing the full mean}
For the numerical calculation we use $x=j/1728$ and the rescaled basis
\[
 (\widetilde h_0,\widetilde h_1,\widetilde h_2)
 =(\Delta^3,\Delta^2 E_4^3/1728,\Delta E_4^6/1728^2).
\]
In this section $G$ denotes its Petersson Gram matrix. The common scale of $G$ cancels from the density. For orientation, the rounded entries are
\[
 10^{18}G\simeq\begin{pmatrix}
 8.806561472&2.583544185&1.771459126\\
 2.583544185&10.439999535&8.453503843\\
 1.771459126&8.453503843&111601.773835
 \end{pmatrix}.
\]
The calculation uses interval enclosures for all entries. The script \texttt{certify36.py} implements the Fourier truncation of Proposition~\ref{gram} and bounds the integration error by the method described in Appendix~\ref{cert}. On each of the two charts we use $4096$ equal subintervals and enclose the Bernstein coefficients of $A_i,D_i$ in degree four. Applying Theorem~\ref{bern} with interval arithmetic gives
\[
 1.8759 < \E\Nr(f_{36}) < 1.9127 .
\]
The matrix uncertainty is included directly in the coefficient intervals. To obtain a narrower enclosure, we integrate the same two densities by validated Gauss--Legendre quadrature. This gives
\[
 1.89426429173 < \E\Nr(f_{36}) < 1.89426429175 .
\]
The contributions of $\delta_1,\delta_2,\delta_3$ are $0.759042953$, $0.859616255$ and $0.275605084$, respectively, rounded to nine decimal places.

As a separate floating-point check, \texttt{check36.py} evaluates both Theorem~\ref{finite} and Corollary~\ref{three} using a common numerical Gram matrix. It uses Fourier orthogonality above height one and tensor Gauss--Legendre quadrature below. Both evaluations give $1.894264292$ to nine decimal places. For other approaches to Petersson scalar products see Cohen \citep{cohen}.

\subsection{Comparing the vertical tails}
The difference between the full vertical contributions is much larger than the difference high in the cusp. To compare the tails with Theorem~\ref{tails}, let $t=1/x=1728/j$ and write $\psi(t)=\sqrt{D_1(t)}/A_1(t)$ for the reciprocal chart. Since $t=1728q+O(q^2)$, the common leading term is $LQ/\pi=1728\psi(0)Q/\pi$. The two tails are obtained by integrating $\psi/\pi$ between zero and the corresponding value of $t$ at height $Y$, in increasing order. Table~\ref{tab:tails} shows how the two ratios approach one.

\begin{table}[htbp]
\centering
\caption{Vertical tails at weight $36$, rounded to the digits shown. The last two columns divide each tail by the common leading term.}\label{tab:tails}
\medskip
\begin{tabular}{ccccc}
\hline
$Y$ & $\mathcal{T}_+(Y)$ & $\mathcal{T}_-(Y)$ & $\pi \mathcal{T}_+(Y)/(LQ)$ & $\pi \mathcal{T}_-(Y)/(LQ)$ \\
\hline
$2$ & $0.182872458$ & $0.182705362$ & $0.888018245$ & $0.887206836$ \\
$3$ & $3.84568723\cdot10^{-4}$ & $3.84567897\cdot10^{-4}$ & $1.000000588$ & $0.999998439$ \\
$4$ & $7.18159646\cdot10^{-7}$ & $7.18159643\cdot10^{-7}$ & $1.000000002$ & $0.999999998$ \\
\hline
\end{tabular}
\end{table}

\section{Discussion}
For $d_k\ge2$, the two vertical geodesics have the same leading contribution high in the cusp. At weight $36$, the full contribution of $\delta_2$ exceeds that of $\delta_1$, but above height $2$ the ordering is reversed (Table~\ref{tab:tails}). The full arcs start at different heights. The first two Fourier modes determine the leading term, and the third enters the coefficient of $Q^2$, which is $M/\pi$ on $\delta_1$ and $-M/\pi$ on $\delta_2$. Proposition~\ref{tailbounds} bounds each omitted contribution at a finite cutoff and recovers the common leading term as the cutoff increases.

For the full mean, the polynomial coordinate separates the forced zeros from the random roots. Once the Gram matrix is known to sufficient precision, the two chart integrals can be bounded by refining their partitions. Corollary~\ref{effective} quantifies how these two sources of error combine for each fixed weight. The argument gives no bound on the computational cost as the weight grows.

The expansion in Theorem~\ref{tails} describes the limit $Y\to\infty$ at fixed $k$. Its error bounds depend on $k$, so it does not determine how the full mean grows with the weight.

\appendix
\numberwithin{equation}{section}
\counterwithin{table}{section}
\counterwithin{figure}{section}
\section{Details of the enclosure at weight 36}\label{cert}
The script \texttt{certify36.py} uses Arb ball arithmetic \citep{arb} through \texttt{python-flint} 0.9.0 at 256-bit precision. We now describe the error bounds used in this computation.

\emph{Quadrature rule.} On a panel of length $2h$ suppose that the integrand is analytic on the closed disc of radius $r>h$ about the midpoint, with modulus at most $B$. Cauchy's coefficient estimate bounds the Taylor remainder after degree $2m-1$ by $B(h/r)^{2m}/(1-h/r)$. The $m$-point Gauss--Legendre rule is exact through this degree and its positive weights sum to $2h$ \citep[Sec.~3.5]{nist}. Bounding both the integral and the quadrature of the remainder gives a panel error at most
\[
 4hB\frac{(h/r)^{2m}}{1-h/r}.
\]

\emph{Gram matrix.} Use $N=52$, $R=1/8$ and the Fourier error bound in Proposition~\ref{gram}, replacing $M_\ell$ by $M_\ell/1728^\ell$ for the rescaled basis. For the finite sums in Step~2 take $16$ equal panels on $[-1/2,1/2]$, $m=40$ and $r=1/4$. On each disc $|z|\le3/4$, so the principal square root $b(z)=\sqrt{1-z^2}$ is analytic, $|b(z)|\le5/4$ and
$\Re b(z)-|\Im z|\ge\sqrt7/4-1/4>2/5$.
For Fourier indices $u,v\ge1$ put $c=2\pi(u+v)$. Writing
\[
 J_c(b)=e^{-cb}\int_0^\infty(b+s)^{34}e^{-cs}\,ds
\]
also gives its analytic continuation. Since $|\cos(2\pi(u-v)z)|\le e^{c|\Im z|}$ and $(5/4+s)^{34}\le 2^{34}((5/4)^{34}+s^{34})$, a bound for the product of this cosine and $J_c(b(z))$ is
\[
 B_{uv}=2^{34}\left(\frac{(5/4)^{34}}{4\pi}+\frac{34!}{(4\pi)^{35}}\right)e^{-2c/5}.
\]
Sum the panel errors with the absolute products of the corresponding Fourier coefficients as weights. Add the Fourier truncation error before inverting the enclosed matrix.

\emph{Chart integrals.} On either chart $A$ has degree at most four. The same holds for $D$, the squared norm of $p\wedge p'$ in the induced inner product, since the minors of $(p,p')$ have degree at most two. On a panel centred at $t_0$ put $r=2h$ and
$V(P)=\sum_{j=1}^4|P^{(j)}(t_0)|r^j/j!$.
Bisect until $P(t_0)>2V(P)$ for both $P=A,D$. The two polynomial images then lie in the right half-plane. Hence $\sqrt D/A$ is analytic there with modulus bounded by
\[
 B=\frac{\sqrt{D(t_0)+V(D)}}{A(t_0)-V(A)} .
\]
With $m=32$, sum the panel enclosures and divide by $\pi$. For the heights in Table~\ref{tab:tails}, both endpoints lie in the reciprocal chart $[-1,1]$. Evaluate the endpoints $1728\Delta/E_4^3$ at $q=\pm Q$ by the same truncation, bounding each omitted series by its weighted absolute sum at $R$ times $(Q/R)^{N+1}$. Running \texttt{python certify36.py -{}-repeat} increases the cutoff to $N=56$ and uses $44$ nodes per Gram matrix panel.

\emph{Implementation and checks.} The author used ChatGPT (OpenAI) to generate both Python scripts and Claude (Anthropic) to assist with numerical checks. The interval computation in \texttt{certify36.py} implements the bounds on Fourier truncation and quadrature errors described above. The script \texttt{check36.py} compares the density and discriminant formulas in floating-point arithmetic using a common numerical Gram matrix. Only the interval computation certifies the bounds in Section~\ref{example}.

\section*{Declaration of competing interest}
The author declares that there are no known competing financial interests or personal relationships that could have appeared to influence the work reported in this paper.

\section*{Funding}
This research did not receive any specific grant from funding agencies in the public, commercial, or not-for-profit sectors.

\section*{Data availability}
The computations in Section~\ref{example} use explicit Fourier expansions and require no external data. The Python scripts \texttt{check36.py} and \texttt{certify36.py} reproduce the floating-point checks and the rigorous enclosures, respectively. Version~1.0.0 of the code is archived on Zenodo \citep{ozkan2026software}. The source code is also available at \url{https://github.com/Recep-Ozkan/real-zeros-random-modular-forms}.

\section*{Acknowledgements}
The author is grateful to Prof.\ Ali Ula\c{s} \"Ozg\"ur Ki\c{s}isel, the author's Ph.D.\ advisor, for valuable guidance and insightful discussions throughout this work. This article is based on the author's Ph.D.\ thesis \citep{ozkan2024real}, submitted to the Graduate School of Natural and Applied Sciences of Middle East Technical University in January 2024.

\section*{Declaration of generative AI and AI-assisted technologies\texorpdfstring{\\}{ }in the manuscript preparation process}
During the preparation of this work, the author used ChatGPT (OpenAI) and Claude (Anthropic) to assist with drafting, language editing, and the development and checking of the code described in Appendix~\ref{cert}. The author independently verified the mathematical arguments and the code, reviewed and edited the manuscript, and takes full responsibility for the content of this article.

\providecommand{\doi}[1]{\href{https://doi.org/#1}{\path{#1}}}


\begin{thebibliography}{28}
\expandafter\ifx\csname natexlab\endcsname\relax\def\natexlab#1{#1}\fi
\providecommand{\url}[1]{\texttt{#1}}
\providecommand{\path}[1]{#1}
\providecommand{\DOIprefix}{doi:}
\providecommand{\ArXivprefix}{arXiv:}
\providecommand{\URLprefix}{URL: }
\providecommand{\Pubmedprefix}{pmid:}
\providecommand{\doi}[1]{\href{http://dx.doi.org/#1}{\path{#1}}}
\providecommand{\Pubmed}[1]{\href{pmid:#1}{\path{#1}}}
\providecommand{\bibinfo}[2]{#2}
\ifx\xfnm\relax \def\xfnm[#1]{\unskip,\space#1}\fi
\bibitem[{Ancona(2021)}]{ancona}
\bibinfo{author}{Ancona, M.}, \bibinfo{year}{2021}.
\newblock \bibinfo{title}{Random sections of line bundles over real {Riemann}
  surfaces}.
\newblock \bibinfo{journal}{Int. Math. Res. Not.} \bibinfo{volume}{2021},
  \bibinfo{pages}{7004--7059}.
\newblock \DOIprefix\doi{10.1093/imrn/rnz051}.
\bibitem[{Apostol(1990)}]{ref-apostol-modular}
\bibinfo{author}{Apostol, T.M.}, \bibinfo{year}{1990}.
\newblock \bibinfo{title}{Modular Functions and Dirichlet Series in Number
  Theory}. volume~\bibinfo{volume}{41} of \textit{\bibinfo{series}{Graduate
  Texts in Mathematics}}.
\newblock \bibinfo{edition}{2nd} ed., \bibinfo{publisher}{Springer},
  \bibinfo{address}{New York, NY}.
\newblock \DOIprefix\doi{10.1007/978-1-4612-0999-7}.
\bibitem[{Armend{\'a}riz et~al.(2019)Armend{\'a}riz, Colman, Coloma, Ghitza,
  Ryan and Ter{\'a}n}]{ref-armendariz}
\bibinfo{author}{Armend{\'a}riz, D.}, \bibinfo{author}{Colman, O.},
  \bibinfo{author}{Coloma, N.}, \bibinfo{author}{Ghitza, A.},
  \bibinfo{author}{Ryan, N.C.}, \bibinfo{author}{Ter{\'a}n, D.},
  \bibinfo{year}{2019}.
\newblock \bibinfo{title}{Analytic evaluation of {H}ecke eigenvalues for
  classical modular forms}.
\newblock \bibinfo{howpublished}{Preprint (v2)}.
\newblock \DOIprefix\doi{10.48550/arXiv.1806.01586}.
\bibitem[{Bayraktar(2016)}]{bayraktar}
\bibinfo{author}{Bayraktar, T.}, \bibinfo{year}{2016}.
\newblock \bibinfo{title}{Equidistribution of zeros of random holomorphic
  sections}.
\newblock \bibinfo{journal}{Indiana Univ. Math. J.} \bibinfo{volume}{65},
  \bibinfo{pages}{1759--1793}.
\newblock \DOIprefix\doi{10.1512/iumj.2016.65.5910}.
\bibitem[{Bayraktar et~al.(2020)Bayraktar, Coman and Marinescu}]{bcm}
\bibinfo{author}{Bayraktar, T.}, \bibinfo{author}{Coman, D.},
  \bibinfo{author}{Marinescu, G.}, \bibinfo{year}{2020}.
\newblock \bibinfo{title}{Universality results for zeros of random holomorphic
  sections}.
\newblock \bibinfo{journal}{Trans. Amer. Math. Soc.} \bibinfo{volume}{373},
  \bibinfo{pages}{3765--3791}.
\newblock \DOIprefix\doi{10.1090/tran/7807}.
\bibitem[{Boyd and Vandenberghe(2004)}]{boyd}
\bibinfo{author}{Boyd, S.}, \bibinfo{author}{Vandenberghe, L.},
  \bibinfo{year}{2004}.
\newblock \bibinfo{title}{Convex Optimization}.
\newblock \bibinfo{publisher}{Cambridge University Press},
  \bibinfo{address}{Cambridge}.
\newblock \DOIprefix\doi{10.1017/CBO9780511804441}.
\bibitem[{Cohen(2013)}]{cohen}
\bibinfo{author}{Cohen, H.}, \bibinfo{year}{2013}.
\newblock \bibinfo{title}{{Haberland}'s formula and numerical computation of
  {Petersson} scalar products}.
\newblock \bibinfo{journal}{Open Book Ser.} \bibinfo{volume}{1},
  \bibinfo{pages}{249--270}.
\newblock \DOIprefix\doi{10.2140/obs.2013.1.249}.
\bibitem[{Deligne(1974)}]{deligne}
\bibinfo{author}{Deligne, P.}, \bibinfo{year}{1974}.
\newblock \bibinfo{title}{La conjecture de {Weil}. {I}}.
\newblock \bibinfo{journal}{Publ. Math. IHES} \bibinfo{volume}{43},
  \bibinfo{pages}{273--307}.
\newblock \DOIprefix\doi{10.1007/BF02684373}.
\bibitem[{Diamond and Shurman(2005)}]{ref-diamond-modular}
\bibinfo{author}{Diamond, F.}, \bibinfo{author}{Shurman, J.},
  \bibinfo{year}{2005}.
\newblock \bibinfo{title}{A First Course in Modular Forms}. volume
  \bibinfo{volume}{228} of \textit{\bibinfo{series}{Graduate Texts in
  Mathematics}}.
\newblock \bibinfo{publisher}{Springer}, \bibinfo{address}{New York, NY}.
\newblock \DOIprefix\doi{10.1007/978-0-387-27226-9}.
\bibitem[{Dinh et~al.(2012)Dinh, Marinescu and Schmidt}]{dms}
\bibinfo{author}{Dinh, T.C.}, \bibinfo{author}{Marinescu, G.},
  \bibinfo{author}{Schmidt, V.}, \bibinfo{year}{2012}.
\newblock \bibinfo{title}{Equidistribution of zeros of holomorphic sections in
  the non-compact setting}.
\newblock \bibinfo{journal}{J. Stat. Phys.} \bibinfo{volume}{148},
  \bibinfo{pages}{113--136}.
\newblock \DOIprefix\doi{10.1007/s10955-012-0526-6}.
\bibitem[{Duke and Jenkins(2008)}]{dj}
\bibinfo{author}{Duke, W.}, \bibinfo{author}{Jenkins, P.},
  \bibinfo{year}{2008}.
\newblock \bibinfo{title}{On the zeros and coefficients of certain weakly
  holomorphic modular forms}.
\newblock \bibinfo{journal}{Pure Appl. Math. Q.} \bibinfo{volume}{4},
  \bibinfo{pages}{1327--1340}.
\newblock \DOIprefix\doi{10.4310/PAMQ.2008.v4.n4.a15}.
\bibitem[{Edelman and Kostlan(1995)}]{ref-edelman-zeros}
\bibinfo{author}{Edelman, A.}, \bibinfo{author}{Kostlan, E.},
  \bibinfo{year}{1995}.
\newblock \bibinfo{title}{How many zeros of a random polynomial are real?}
\newblock \bibinfo{journal}{Bull. Amer. Math. Soc.} \bibinfo{volume}{32},
  \bibinfo{pages}{1--37}.
\newblock \DOIprefix\doi{10.1090/S0273-0979-1995-00571-9}.
\bibitem[{Ghosh and Sarnak(2012)}]{ref-ghosh}
\bibinfo{author}{Ghosh, A.}, \bibinfo{author}{Sarnak, P.},
  \bibinfo{year}{2012}.
\newblock \bibinfo{title}{Real zeros of holomorphic {H}ecke cusp forms}.
\newblock \bibinfo{journal}{J. Eur. Math. Soc.} \bibinfo{volume}{14},
  \bibinfo{pages}{465--487}.
\newblock \DOIprefix\doi{10.4171/JEMS/308}.
\bibitem[{Gunning(1962)}]{ref-gunning}
\bibinfo{author}{Gunning, R.C.}, \bibinfo{year}{1962}.
\newblock \bibinfo{title}{Lectures on Modular Forms}.
\newblock Number~\bibinfo{number}{48} in \bibinfo{series}{Annals of Mathematics
  Studies}, \bibinfo{publisher}{Princeton University Press},
  \bibinfo{address}{Princeton, NJ}.
\bibitem[{Huang et~al.(2025)Huang, Lester, Wigman and Yesha}]{hlwy}
\bibinfo{author}{Huang, B.}, \bibinfo{author}{Lester, S.},
  \bibinfo{author}{Wigman, I.}, \bibinfo{author}{Yesha, N.},
  \bibinfo{year}{2025}.
\newblock \bibinfo{title}{On the supremum of random cusp forms}.
\newblock \bibinfo{howpublished}{Preprint}.
\newblock \DOIprefix\doi{10.48550/arXiv.2508.16813}.
\bibitem[{Johansson(2017)}]{arb}
\bibinfo{author}{Johansson, F.}, \bibinfo{year}{2017}.
\newblock \bibinfo{title}{{Arb}: Efficient arbitrary-precision midpoint-radius
  interval arithmetic}.
\newblock \bibinfo{journal}{IEEE Trans. Comput.} \bibinfo{volume}{66},
  \bibinfo{pages}{1281--1292}.
\newblock \DOIprefix\doi{10.1109/TC.2017.2690633}.
\bibitem[{Kac(1943)}]{ref-kac}
\bibinfo{author}{Kac, M.}, \bibinfo{year}{1943}.
\newblock \bibinfo{title}{On the average number of real roots of a random
  algebraic equation}.
\newblock \bibinfo{journal}{Bull. Amer. Math. Soc.} \bibinfo{volume}{49},
  \bibinfo{pages}{314--320}.
\newblock \DOIprefix\doi{10.1090/S0002-9904-1943-07912-8}.
\bibitem[{Liu and Zielinski(2025)}]{liu}
\bibinfo{author}{Liu, B.}, \bibinfo{author}{Zielinski, D.},
  \bibinfo{year}{2025}.
\newblock \bibinfo{title}{Semipositive line bundles on punctured {Riemann}
  surfaces: {Bergman} kernels and random zeros}.
\newblock \bibinfo{journal}{Anal. Math. Phys.} \bibinfo{volume}{15},
  \bibinfo{pages}{38}.
\newblock \DOIprefix\doi{10.1007/s13324-025-01030-4}.
\bibitem[{Matom{\"a}ki(2016)}]{mato}
\bibinfo{author}{Matom{\"a}ki, K.}, \bibinfo{year}{2016}.
\newblock \bibinfo{title}{Real zeros of holomorphic {Hecke} cusp forms and
  sieving short intervals}.
\newblock \bibinfo{journal}{J. Eur. Math. Soc.} \bibinfo{volume}{18},
  \bibinfo{pages}{123--146}.
\newblock \DOIprefix\doi{10.4171/JEMS/585}.
\bibitem[{Moore et~al.(2009)Moore, Kearfott and Cloud}]{moore}
\bibinfo{author}{Moore, R.E.}, \bibinfo{author}{Kearfott, R.B.},
  \bibinfo{author}{Cloud, M.J.}, \bibinfo{year}{2009}.
\newblock \bibinfo{title}{Introduction to Interval Analysis}.
\newblock \bibinfo{publisher}{Society for Industrial and Applied Mathematics},
  \bibinfo{address}{Philadelphia}.
\newblock \DOIprefix\doi{10.1137/1.9780898717716}.
\bibitem[{Olver et~al.(2010)Olver, Lozier, Boisvert and Clark}]{nist}
\bibinfo{editor}{Olver, F.W.J.}, \bibinfo{editor}{Lozier, D.W.},
  \bibinfo{editor}{Boisvert, R.F.}, \bibinfo{editor}{Clark, C.W.} (Eds.),
  \bibinfo{year}{2010}.
\newblock \bibinfo{title}{{NIST} Handbook of Mathematical Functions}.
\newblock \bibinfo{publisher}{Cambridge University Press},
  \bibinfo{address}{New York}.
\bibitem[{{\"O}zkan(2024)}]{ozkan2024real}
\bibinfo{author}{{\"O}zkan, R.}, \bibinfo{year}{2024}.
\newblock \bibinfo{title}{Real zeros of random modular forms}.
\newblock Ph.D. thesis. Middle East Technical University.
\newblock \URLprefix \url{https://open.metu.edu.tr/handle/11511/107825}.
\bibitem[{{\"O}zkan(2026)}]{ozkan2026software}
\bibinfo{author}{{\"O}zkan, R.}, \bibinfo{year}{2026}.
\newblock \bibinfo{title}{Real zeros of random modular forms: certified
  computations at weight 36}.
\newblock \bibinfo{howpublished}{Version v1.0.0 [software], {Zenodo}}.
\newblock \DOIprefix\doi{10.5281/zenodo.25667264}.
\bibitem[{Rankin and Swinnerton-Dyer(1970)}]{ref-rankin-eisenstein}
\bibinfo{author}{Rankin, F.K.C.}, \bibinfo{author}{Swinnerton-Dyer, H.P.F.},
  \bibinfo{year}{1970}.
\newblock \bibinfo{title}{On the zeros of {E}isenstein series}.
\newblock \bibinfo{journal}{Bull. Lond. Math. Soc.} \bibinfo{volume}{2},
  \bibinfo{pages}{169--170}.
\newblock \DOIprefix\doi{10.1112/blms/2.2.169}.
\bibitem[{Serre(1973)}]{ref-serre}
\bibinfo{author}{Serre, J.P.}, \bibinfo{year}{1973}.
\newblock \bibinfo{title}{A Course in Arithmetic}. volume~\bibinfo{volume}{7}
  of \textit{\bibinfo{series}{Graduate Texts in Mathematics}}.
\newblock \bibinfo{publisher}{Springer-Verlag}, \bibinfo{address}{New York}.
\newblock \DOIprefix\doi{10.1007/978-1-4684-9884-4}.
\bibitem[{Titi and Garloff(2017)}]{titi2017}
\bibinfo{author}{Titi, J.}, \bibinfo{author}{Garloff, J.},
  \bibinfo{year}{2017}.
\newblock \bibinfo{title}{Fast determination of the tensorial and simplicial
  {Bernstein} forms of multivariate polynomials and rational functions}.
\newblock \bibinfo{journal}{Reliable Computing} \bibinfo{volume}{25},
  \bibinfo{pages}{24--37}.
\newblock \URLprefix
  \url{https://www.reliable-computing.org/reliable-computing-25-pp-024-037.pdf}.
\bibitem[{Titi and Garloff(2021)}]{titi}
\bibinfo{author}{Titi, J.}, \bibinfo{author}{Garloff, J.},
  \bibinfo{year}{2021}.
\newblock \bibinfo{title}{Bounds for the range of a complex polynomial over a
  rectangular region}.
\newblock \bibinfo{journal}{J. Comput. Appl. Math.} \bibinfo{volume}{391},
  \bibinfo{pages}{113377}.
\newblock \DOIprefix\doi{10.1016/j.cam.2020.113377}.
\bibitem[{Zagier(2008)}]{zagier}
\bibinfo{author}{Zagier, D.}, \bibinfo{year}{2008}.
\newblock \bibinfo{title}{Elliptic modular forms and their applications}, in:
  \bibinfo{editor}{Ranestad, K.} (Ed.), \bibinfo{booktitle}{The 1-2-3 of
  Modular Forms}. \bibinfo{publisher}{Springer}, \bibinfo{address}{Berlin,
  Heidelberg}, pp. \bibinfo{pages}{1--103}.
\newblock \DOIprefix\doi{10.1007/978-3-540-74119-0_1}.

\end{thebibliography}
\end{document}